\documentclass[preprint, 11pt, 3p, draft]{elsarticle}

\usepackage{color}
\usepackage{soul}
\usepackage[english]{babel}
\usepackage{graphicx}
\usepackage{amssymb,amsfonts,amsmath,calc,amstext}

\usepackage{mathrsfs}
\usepackage{amsmath}
\usepackage{graphicx}
\usepackage{epsfig}
\usepackage{subfig}
\usepackage{setspace}
\usepackage{tikz}
\usepackage{picture,xcolor}
\makeatletter

\newcommand{\Rmnum}[1]{\expandafter\@slowromancap\romannumeral #1@}
\makeatother

\newenvironment{proof}
 {\noindent{\bf Proof.}}

 \def\qed{\hbox{}\nobreak\hfill \vrule width 1.4mm height 1.4mm depth
0mm \par \goodbreak
\smallskip}

\newtheorem{theorem}{Theorem}

\newtheorem{example}{Example}
\newtheorem{proposition}{Proposition}
\newtheorem{remark}{Remark}

\begin{document}

\title{Revisiting the characterization of uninorms continuous on the open unit square}

\begin{frontmatter}

\author[Jinan]{Wenwen Zong}
\ead{zongwen198811@163.com}

\author[Suzhou]{Yong Su\corref{cor1}}
\ead{yongsu88@163.com}

\author[rvt2,rvt4]{Radko Mesiar}
\ead{radko.mesiar@stuba.sk}

\tnotetext[22]{This work is supported by the National Natural Science Foundation of China (Grant no.12271393), the Natural Science Foundation of Shandong Province (Grant no.ZR2023MA092), and Youth Innovative Research Team Plan of Higher Education of Shandong Province (Grant no.2023KJ103). Radko Mesiar is supported by the grant VEGA 1/0036/23.}

\cortext[cor1]{Corresponding author.}
\address[Jinan]{School of Mathematical Sciences, University of Jinan, Jinan, 250022, China}

\address[Suzhou]{School of Mathematics Science, Suzhou University of Science and Technology, Suzhou, Jiangsu 215009, China}

\address[rvt2]{CE IT4Innovations -- Institute for Research and Applications of Fuzzy Modeling, University of Ostrava,  30. dubna 22, 701 03 Ostrava, Czech Republic}
\address[rvt4]{Department of Mathematics and Descriptive Geometry, Faculty of Civil Engineering, Slovak University of Technology, Radlinsk\'{e}ho 11, 810 05 Bratislava  Slovakia}

\begin{abstract}
The class of uninorms continuous on the open unit square constitutes one of the most important families of uninorms on the unit interval. Hu and Li first provided a characterization of these uninorms, while Ruiz and Torrens later refined this result by proving that every uninorm in this class admits a representation either as a combination of two continuous t-norms and a representable uninorm, or as a combination of two continuous t-conorms and a representable uninorm. In their representation theorem, the construction part is understood to allow the two continuous t-norms or t-conorms to be chosen arbitrarily to produce such a uninorm. However, we show in this note that this is not always the case, and additional hypotheses are required for the construction to work in some situations. Our results refine the original characterization by establishing the necessary and sufficient condition for the construction to be valid over these subclasses.
\end{abstract}


\end{frontmatter}

\section{Introduction}

Yager and Rybalov~\cite{Yager} introduced uninorms as a generalization of both t-norms and t-conorms. A \emph{uninorm} is a function $U: [0,1]^2 \rightarrow [0,1]$ that is commutative, associative, increasing and has a neutral element $e \in [0,1]$. Clearly, a uninorm is a t-norm whenever $e = 1$, and a t-conorm whenever $e = 0$. Describing the full structure of the entire class of uninorms remains challenging, and thus several classes of uninorms have been put forward, including the classes of $\mathcal{U}_{\rm min}$ and $\mathcal{U}_{\mathrm{max}}$, and representable uninorms, idempotent uninorms,  uninorms continuous on the open unit square $]0, 1[^2$, locally internal uninorms, and uninorms with continuous underlying functions (see \cite{SuZongMesiarova-ZemankovaMesiarDe Baets25} for detail). In this paper, we focus on the class of uninorms continuous on the open unit square $]0,1[^2$; such uninorms were characterized in \cite{HuLi01}; an improvement was reported in \cite{RuizTorrens06}. Recall a special subclass of these type of uninorms, namely representable uninorms which are non-continuous only in points $(0,1)$ and $(1,0)$. These type of operations was already discussed
by Dombi in \cite{Dombi81}, and by Klement et al.\,in \cite{KlementMesiarPap96}, and each representable uninorm is additively generated by an additive generator $h \colon [0,1] \to [-\infty, +\infty]$ vanishing in the neutral element $e$.

\begin{theorem} \label{huli} {\rm (\citep[Theorem 4.5]{HuLi01}, \citep[Theorem 5]{RuizTorrens06} for the current version)} If $U$ is a uninorm continuous on $]0,1[^2$ with
neutral element $e \in\,]0, 1[$, then either of the following cases is satisfied:\begin{itemize}
 \item[{\rm (i)}] There exist $\mu \in [0, e[$, $\lambda \in [0, \mu]$, two continuous
t-norms $T_1$ and $T_2$ and a representable uninorm $R$ such that $U$ can be
represented as
\begin{eqnarray*}
U(x, y) = U(y, x) \in \{\lambda, 1\}, \hbox{if }(x,y) \in \{(\lambda, 1), (1, \lambda)\}
\end{eqnarray*}
 and
\begin{eqnarray}
% \nonumber to remove numbering (before each equation)
 U(x,y) = \left \{ \begin{array}{ll}
 \lambda T_1\Big(\frac{x}{\lambda}, \frac{y}{\lambda}\Big) &,\ \hbox{if }x, y \in
[0, \lambda],\\
 \lambda + (\mu - \lambda) T_2\Big(\frac{x - \lambda}{\mu - \lambda}, \frac{y -
\lambda}{\mu - \lambda}\Big) &,\ \hbox{if }x, y \in [\lambda, \mu],\\
 \mu + (1 - \mu) R \Big(\frac{x - \mu}{1 - \mu}, \frac{y - \mu}{1 - \mu}\Big) &,\ \hbox{if }x, y \in\,]\mu, 1[,\\
 1 &,\ \hbox{if }\min(x,y) \in\,]\lambda, 1]\ \hbox{and }\max(x,y) = 1,\\
 \min(x,y) &,\ \hbox{otherwise}.
 \end{array}\right. \label{cosmin}
\end{eqnarray}

\item[{\rm (ii)}] There exist $\nu \in\,]e, 1]$, $\omega \in [\nu, 1]$, two continuous
t-conorms $S_1$ and $S_2$ and a representable uninorm $R$ such that $U$ can be
represented as
\begin{eqnarray*}
U(x, y) = U(y, x) \in \{0, \omega\}, \hbox{if }(x,y) \in \{(0, \omega), (\omega, 0)\}
\end{eqnarray*}
 and
\begin{eqnarray}
% \nonumber to remove numbering (before each equation)
 U(x,y) = \left \{ \begin{array}{ll}
 \nu R \Big(\frac{x}{\nu}, \frac{y}{\nu}\Big) &,\ \hbox{if }x, y \in\,]0, \nu[,\\
\nu + (\omega - \nu) S_1\Big(\frac{x - \nu}{\omega - \nu}, \frac{y - \nu}{\omega
- \nu}\Big) &,\ \hbox{if }x, y \in [\nu, \omega],\\
\omega + (1 - \omega) S_2\Big(\frac{x - \omega}{1 - \omega}, \frac{y - \omega}{1
- \omega}\Big) &,\ \hbox{if }x, y \in [\omega, 1],\\
 0 &,\ \hbox{if }\max(x,y) \in [0, \omega[\ \hbox{and }\min(x,y) = 0,\\
 {\rm max}(x,y) &,\ \hbox{otherwise}.
 \end{array}\right. \label{cosmax}
\end{eqnarray}
 \end{itemize}
\end{theorem}
Note that taking $\mu=0$ in Case (i), or $\nu=1$  in Case (ii), yields representable uninorms in both cases. In the limiting case $\lambda=\mu$ in Case (i), the interval $[\lambda,\mu]$ collapses to a singleton, so only the continuous t-norm $T_1$ is relevant to the construction, while $T_2$ becomes vacuous. In the limiting case  $\omega = \nu$ in Case (ii), the interval $[\nu,\omega]$ collapses to a singleton, so only the continuous t-conorm $S_2$ is relevant to the construction, while $S_1$ becomes vacuous. We emphasize that there are no restrictions imposed on the two continuous t-norms and the representable uninorm when constructing the uninorm by the method of Case (i); they may be selected arbitrarily. A similar remark applies to Case (ii). In this note, we first give an example to demonstrate that the function $U$ constructed in Case (i) of Theorem \ref{huli}, which satisfies $U(\lambda,1) = \lambda$, need not be associative. We then prove that, under this setting, $U$ is associative if and only if $T_2$ is positive. Case (ii) can be treated analogously. Recall that a t-norm $T$ is said to be positive (note that sometimes this property is called, equivalently, that $T$ has no zero divisors) if  $T(x,y)=0$ implies $x=0$ or $y=0$; a t-conorm $S$ is said to be positive (or, equivalently, $S$ has no unit multipliers) if  $S(x,y)=1$ implies $x=1$ or $y=1$.

\section{Main results}

The following example shows that the function $U$ constructed in Case (i) of Theorem \ref{huli}, which satisfies \(U(\lambda,1) = \lambda\), need not be associative.

\begin{example}
Consider $\lambda = 1/8$, $\mu = 1/4$, $T_1(x, y) = \min(x,y)$, $T_2(x,y) = \max(x+y-1,0)$ (i.e., the Lukasiewicz t-norm) and
\[R(x,y)=
\begin{cases}
0, & \hbox{if }(x,y) \in \{(0,1), (1,0)\},\\
\dfrac{x y}{x y+(1-x)(1-y)}, & \hbox{otherwise}
\end{cases}
\]
(i.e., `3-$\Pi$' operator proposed by Yager, which is a representable uninorm with an additive generator $h$ given by  $h(x) = \log \frac{x}{1-x}$). The function $U\colon [0,1]^2 \to [0,1]$ constructed by Theorem \ref{huli}(i) with $U(\lambda,1) = \lambda$ is given by
\begin{eqnarray*}
% \nonumber to remove numbering (before each equation)
 U(x,y) = \left \{ \begin{array}{ll}
\dfrac{1+\max(8x+8y-3,0)}{8} &,\ \hbox{if }x, y \in [1/8, 1/4],\\
\dfrac{20xy-8x-8y+5}{32xy-20x-20y+17} &,\ \hbox{if }x, y \in\,]1/4, 1[,\\
 1 &,\ \hbox{if }\min(x,y) \in\,]1/8, 1]\ \hbox{and }\max(x,y) = 1,\\
 \min(x,y) &,\ \hbox{otherwise}.
 \end{array}\right.
\end{eqnarray*}
However,
\[
U \left (1, U\left(\frac{3}{16}, \frac{3}{16} \right)\right) = \frac{1}{8} \neq 1 =  U \left(U \left(1, \frac{3}{16}\right), \frac{3}{16}\right)
\]
i.e., $U$ is not associative and hence not a uninorm.
\end{example}

As illustrated by the foregoing example, extra conditions are required in Theorem \ref{huli} to guarantee associativity. Before proceeding, we review the ordinal sum of semigroups in Clifford's sense.

\begin{theorem}\label{ordinalsum}
{\rm (See \cite{Clifford54})} Let $\Gamma \neq \emptyset$ be a totally ordered set, $(G_{\alpha})_{\alpha \in \Gamma}$, with $G_{\alpha} = \langle X_{\alpha}; F_{\alpha} \rangle$ be a family of semigroups. Assume that, for any $\alpha, \beta \in \Gamma$ with $\alpha \prec \beta$, the sets $X_{\alpha}$ and $X_{\beta}$, are either disjoint or $X_{\alpha} \cap X_{\beta}= \{x_{\alpha,\beta}\}$, where $x_{\alpha,\beta}$ is both the neutral element of $G_{\alpha}$ and the annihilator of $G_{\beta}$, where for each $\gamma \in \Gamma$ the inequality $\alpha \prec \gamma \prec \beta$ yields $X_{\gamma} = \{x_{\alpha,\beta}\}$. Set $X = \underset{\alpha \in \Gamma}\bigcup X_{\alpha}$ and define the bivariate function $F$ on $X$ by
\begin{eqnarray}\label{ordinal sum}
F(x, y) = \left \{ \begin{array}{ll}
F_{\alpha}(x, y) &,\ \hbox{if } x, y \in X_{\alpha},\\
x &,\ \hbox{if }x \in X_{\alpha},\ y \in X_{\beta}\ \text{and}\ \alpha \prec \beta,\\
y &,\ \hbox{if }x \in X_{\alpha},\ y \in X_{\beta}\ \text{and}\ \alpha \succ \beta.
\end{array}\right.
\end{eqnarray}
Then $G =(X, F)$ is a semigroup. Here $G$ is commutative if and only if, for each $\alpha \in \Gamma$, the semigroup $G_{\alpha}$ is commutative.
\end{theorem}

\begin{proposition}\label{C1}
Let $U\colon [0,1]^2 \to [0,1]$ be a function and $e \in ]0, 1[$. Suppose there exist $\mu\in[0,e[$, $\lambda\in[0,\mu[$, two continuous t-norms $T_1, T_2$, and a representable uninorm $R$ such that
\[
U(x,y) = \lambda \quad \text{whenever } (x,y)\in\{(\lambda,1),(1,\lambda)\},
\]
and $U(x,y)$ is given by \eqref{cosmin} whenever $(x,y)\in [0,1]^2\setminus\{(\lambda,1),(1,\lambda)\}$. Then $U$ is associative if and only if $T_2$ is positive.
\end{proposition}

\begin{proof}
Suppose that $U$ is associative. If $T_2$ is not positive, i.e., there exist $x, y \in ]0, 1[$ such that $T_2(x, y) = 0$, then there exist $x', y' \in ]\lambda, \mu[$ such that $U(x', y') = \lambda$ and $U(1, U(x',y')) = U(1, \lambda) = \lambda$. However,
\begin{eqnarray*}
U(U(1, x'), y') = U(1, y') = 1 \neq \lambda = U(1, U(x',y')).
\end{eqnarray*}
This contradicts the associativity of $U$. Therefore, $T_2$ is positive.

Suppose that $T_2$ is positive. Let $\{\alpha,\beta,\gamma,\delta\}$ be a chain under the order $\prec$ defined by $\alpha \prec \delta \prec \beta \prec \gamma$. Let $I_\alpha = [0, \lambda]$, $I_{\beta}= ]\lambda, \mu]$, $I_\gamma = ]\mu, 1[$ and $I_\delta = \{1\}$. For any closed subinterval $[a, b] \subseteq [0, 1]$ and any binary function $A: [0, 1]^2 \to [0, 1]$, we define the function $A^{[a, b]}: [a, b]^2 \to [a, b]$ by:
\begin{eqnarray*}
A^{[a, b]}(x,y) = a +(b -a) A \left (\frac{x -a}{b -a}, \frac{y -a}{b -a}\right).
\end{eqnarray*}
Let $T_\alpha = T_1^{[0, \lambda]}$, $T_\beta = T_2^{[\lambda, \mu]}$ and $R_\gamma = R^{[\mu, 1]}$. Then $(I_\alpha, T_\alpha)$, $(I_\beta, T_\beta|_{I_\beta^2})$ and $(I_\gamma, R_\gamma|_{I_\gamma^2})$ are semigroups. Let $\mathrm{Id}$ be the binary operation on $I_\delta$ given by $\mathrm{Id}(1,1)=1$. Then $(I_\delta, \mathrm{Id})$ is also a semigroup. It is straightforward to check that $U$ coincides with the ordinal sum of these semigroups. Therefore, $U$ is associative.\qed
\end{proof}

\begin{remark}
In Proposition \ref{C1}, we assume $\lambda < \mu$. For $\lambda = \mu$, the interval $[\lambda,\mu]$ collapses to a singleton,  which makes $T_2$ vacuous and irrelevant to the associativity of $U$.
\end{remark}

Similarly, we have the following result for the non-degenerate case $\nu < \omega$.

\begin{proposition}\label{C2}
Let $U\colon [0,1]^2 \to [0,1]$ be a function and $e \in ]0, 1[$. Suppose there exist $\nu \in\,]e, 1]$, $\omega \in ]\nu, 1]$, two continuous
t-conorms $S_1$ and $S_2$ and a representable uninorm $R$ such that $U$ can be
represented as
\begin{eqnarray*}
U(x, y) = \omega \quad \hbox{whenever  }(x,y) \in \{(0, \omega), (\omega, 0)\}
\end{eqnarray*}
 and $U(x,y)$ is given by \eqref{cosmax} whenever $(x,y)\in [0,1]^2\setminus\{(0, \omega), (\omega, 0)\}$. Then $U$ is associative if and only if $S_1$ is positive.
\end{proposition}

Combining the above observations with \cite{HuLi01} and \cite{RuizTorrens06}, we obtain the following characterization of uninorms continuous on the open unit square.

\begin{theorem} \label{main} If $U$ is a uninorm continuous on $]0,1[^2$ with
neutral element $e \in\,]0, 1[$, then either of the following cases is satisfied:

\begin{itemize}
 \item[{\rm (i)}] There exist $\mu \in [0, e[$, $\lambda \in [0, \mu]$, two continuous
t-norms $T_1$ and $T_2$ and a representable uninorm $R$ such that $U$ can be
represented as
\begin{eqnarray}
% \nonumber to remove numbering (before each equation)
 U(x,y) = \left \{ \begin{array}{ll}
 \lambda T_1\Big(\frac{x}{\lambda}, \frac{y}{\lambda}\Big) &,\ \hbox{if }x, y \in
[0, \lambda],\\
 \lambda + (\mu - \lambda) T_2\Big(\frac{x - \lambda}{\mu - \lambda}, \frac{y -
\lambda}{\mu - \lambda}\Big) &,\ \hbox{if }x, y \in [\lambda, \mu],\\
 \mu + (1 - \mu) R \Big(\frac{x - \mu}{1 - \mu}, \frac{y - \mu}{1 - \mu}\Big) &,\ \hbox{if }x, y \in\,]\mu, 1[,\\
 1 &,\ \hbox{if }\min(x,y) \in\,[\lambda, 1]\ \hbox{and }\max(x,y) = 1,\\
 \min(x,y) &,\ \hbox{otherwise}.
 \end{array}\right.
\end{eqnarray}

\item[{\rm (ii)}] There exist $\mu \in [0, e[$, $\lambda \in [0, \mu]$, a continuous
t-norm $T_1$, a positive and continuous t-norm  $T_2$ and a representable uninorm $R$ such that $U$ can be
represented as
\begin{eqnarray}
% \nonumber to remove numbering (before each equation)
 U(x,y) = \left \{ \begin{array}{ll}
 \lambda T_1\Big(\frac{x}{\lambda}, \frac{y}{\lambda}\Big) &,\ \hbox{if }x, y \in
[0, \lambda],\\
 \lambda + (\mu - \lambda) T_2\Big(\frac{x - \lambda}{\mu - \lambda}, \frac{y -
\lambda}{\mu - \lambda}\Big) &,\ \hbox{if }x, y \in [\lambda, \mu],\\
 \mu + (1 - \mu) R \Big(\frac{x - \mu}{1 - \mu}, \frac{y - \mu}{1 - \mu}\Big) &,\ \hbox{if }x, y \in\,]\mu, 1[,\\
 1 &,\ \hbox{if }\min(x,y) \in\,]\lambda, 1]\ \hbox{and }\max(x,y) = 1,\\
 \min(x,y) &,\ \hbox{otherwise}.
 \end{array}\right.\label{Ucos,min2}
\end{eqnarray}

\item[{\rm (iii)}] There exist $\nu \in\,]e, 1]$, $\omega \in [\nu, 1]$, two continuous
t-conorms $S_1$ and $S_2$ and a representable uninorm $R$ such that $U$ can be
represented as
\begin{eqnarray}
% \nonumber to remove numbering (before each equation)
 U(x,y) = \left \{ \begin{array}{ll}
 \nu R \Big(\frac{x}{\nu}, \frac{y}{\nu}\Big) &,\ \hbox{if }x, y \in\,]0, \nu[,\\
\nu + (\omega - \nu) S_1\Big(\frac{x - \nu}{\omega - \nu}, \frac{y - \nu}{\omega
- \nu}\Big) &,\ \hbox{if }x, y \in [\nu, \omega],\\
\omega + (1 - \omega) S_2\Big(\frac{x - \omega}{1 - \omega}, \frac{y - \omega}{1
- \omega}\Big) &,\ \hbox{if }x, y \in [\omega, 1],\\
 0 &,\ \hbox{if }\max(x,y) \in [0, \omega]\ \hbox{and }\min(x,y) = 0,\\
 {\rm max}(x,y) &,\ \hbox{otherwise}.
 \end{array}\right.
\end{eqnarray}

\item[{\rm (iv)}] There exist $\nu \in\,]e, 1]$, $\omega \in [\nu, 1]$, a positive and continuous
t-conorm $S_1$, a  continuous t-conorm  $S_2$ and a representable uninorm $R$ such that $U$ can be
represented as
\begin{eqnarray}
% \nonumber to remove numbering (before each equation)
 U(x,y) = \left \{ \begin{array}{ll}
 \nu R \Big(\frac{x}{\nu}, \frac{y}{\nu}\Big) &,\ \hbox{if }x, y \in\,]0, \nu[,\\
\nu + (\omega - \nu) S_1\Big(\frac{x - \nu}{\omega - \nu}, \frac{y - \nu}{\omega
- \nu}\Big) &,\ \hbox{if }x, y \in [\nu, \omega],\\
\omega + (1 - \omega) S_2\Big(\frac{x - \omega}{1 - \omega}, \frac{y - \omega}{1
- \omega}\Big) &,\ \hbox{if }x, y \in [\omega, 1],\\
 0 &,\ \hbox{if }\max(x,y) \in [0, \omega[\ \hbox{and }\min(x,y) = 0,\\
 {\rm max}(x,y) &,\ \hbox{otherwise}.
 \end{array}\right.
\end{eqnarray}
 \end{itemize}
\end{theorem}

\begin{remark}
We draw attention to two degenerate situations for the constructions in Cases (i) and (ii).
\begin{itemize}
  \item When $\lambda=\mu$, the interval $[\lambda,\mu]$ collapses to a singleton, rendering $T_2$ vacuous, so the construction does not depend on $T_2$.
  \item When $\mu=0$, it follows that $\lambda=0$, both $T_1$ and $T_2$ become vacuous, and $U$ reduces to a representable uninorm.
\end{itemize}
Similarly, analogous comments apply to Cases (iii) and (iv). The two degenerate situations $\omega=\nu$ and $\nu=1$ behave in the corresponding way.
\end{remark}

For a uninorm U, its dual $U_d\colon [0,1]^2\to [0,1]$ is defined as
\begin{eqnarray*}
U_d(x, y) = 1 - U(1- x, 1 - y).
\end{eqnarray*}
Duality preserves the uninorm property: the dual of any uninorm remains a uninorm.    We thus  may stress that dual to
case (i) in Theorem 3 is the case (iii), dual to (ii) is (iv).

\begin{example}\label{1}
Let $\lambda=0$ and $\mu=\frac14$. Let $T_2$ be the product t-norm $T_2(x,y)=xy$, which is a positive continuous t-norm, and define the representable uninorm $R_T$ with neutral element $\frac12$ by
\[
R_T(x,y)=\frac12+\frac{1}{\pi}\arctan\left(\tan\left(\pi\left(x-\frac12\right)\right)+\tan\left(\pi\left(y-\frac12\right)\right)\right),\quad 0<x,y<1.
\]
Then the function $U:[0,1]^2\to[0,1]$ constructed from \eqref{Ucos,min2} is as follows:
\[
U(x,y)=
\begin{cases}
4xy, & x,y\in\left[0,\tfrac14\right],\\[6pt]
\dfrac58+\dfrac{3}{4\pi}\arctan\left(\tan\dfrac{\pi(8x-5)}{6}+\tan\dfrac{\pi(8y-5)}{6}\right), & x,y\in\left]\tfrac14,1\right[,\\[6pt]
1, & \min(x,y)\in\left]0,1\right],\ \max(x,y)=1,\\[6pt]
\min(x,y), & \text{otherwise}.
\end{cases}
\]
Theorem \ref{main} indicates that $U$ is a uninorm with neutral element $\tfrac58$, continuous on $]0,1[^2$.
\end{example}

\begin{example}
Let $\nu=\dfrac{3}{4}$ and $\omega=\dfrac{7}{8}$. Take $S_1(x,y) = S_2(x,y)=\max(x,y)$, which is a positive continuous t-conorm, and consider $R_T$ in Example \ref{1}.
Define the function \(U:[0,1]^2\to[0,1]\) by
\[
U(x,y)=
\begin{cases}
\frac38-\frac{3}{4\pi}\arctan\left(\cot\frac{4\pi x}{3}+\cot\frac{4\pi y}{3}\right)
& , 0<x,y<\dfrac34,\\[10pt]
0
& , \max(x,y)\in\left[0,\dfrac78\right[\text{ and }\min(x,y)=0,\\[10pt]
\max(x,y)
& , \text{ otherwise}.
\end{cases}
\]
Then $U$ is a uninorm with neutral element $3/8$ admitting the representation of type (iv) in Theorem \ref{main}.
\end{example}

\section{Conclusion}

In this note, we have revisited the representation theorem for uninorms continuous on the open unit square given in Theorem \ref{huli}. We have shown that an extra condition is required only for those constructions in Case (i) satisfying \(U(\lambda,1)=\lambda\) to guarantee associativity of the resulting uninorm. More precisely, under the constraint $U(\lambda,1)=\lambda$, the constructed function is a uninorm if and only if the t-norm $T_2$ is positive, and Case (ii) can be treated analogously. Our results refine the original characterization by identifying this necessary and sufficient assumption for this specific subclass, and illustrate that arbitrary continuous t-norms/conorms are not sufficient to ensure associativity in such constructions.
%\section*{References}

\bibliographystyle{plain}

\end{document}